\documentclass[11pt,a4paper]{article}
\usepackage[margin=28mm,headheight=14pt]{geometry}
\usepackage[T1]{fontenc}
\usepackage[utf8]{inputenc}
\usepackage{lmodern,microtype}
\usepackage{amsmath,amssymb,amsthm,mathtools}
\usepackage{xcolor}
\definecolor{ink}{RGB}{24,65,97}
\usepackage[colorlinks=true,linkcolor=ink,citecolor=ink,urlcolor=ink,pdfencoding=auto]{hyperref}
\hypersetup{pdftitle={The planar Michie--King evolution below critical mass. An extension of the result announced in Commun. Math. Phys. 382 (2021)},
pdfauthor={Robert Sta\'nczy and Dorota Bors},pdfsubject={Nonlinear parabolic equations}}
\numberwithin{equation}{section}
\newtheorem{theorem}{Theorem}
\newtheorem{lemma}{Lemma}
\newtheorem{proposition}{Proposition}
\theoremstyle{definition}
\newtheorem{definition}{Definition}
\theoremstyle{remark}
\newtheorem{remark}{Remark}
\newcommand{\Om}{\Omega}
\newcommand{\G}{\mathcal G}
\newcommand{\E}{\mathcal E}
\newcommand{\D}{\mathcal D}
\newcommand{\R}{\mathbb R}
\newcommand{\eps}{\varepsilon}
\newcommand{\grad}{\nabla}
\newcommand{\diver}{\operatorname{div}}
\newcommand{\dd}{\,\mathrm{d}}
\newcommand{\norm}[2]{\lVert #1\rVert_{#2}}
\newcommand{\ip}[2]{\langle #1,#2\rangle}
\newcommand{\doi}[1]{\href{https://doi.org/#1}{\mbox{\textup{doi:\,#1}}}}
\newcommand{\qt}{Q_T}
\newcommand{\xr}{\mathcal X}
\newcommand{\V}{V}
\newcommand{\Ve}{V'}

\DeclareMathOperator{\dist}{dist}
\allowdisplaybreaks[2]
\title{\vspace{-2.2em}\Large\bfseries The planar Michie--King evolution below critical mass\\[3pt]
\large\mdseries An extension of the result announced in \textit{Commun. Math. Phys.} 382 (2021)}
\author{\normalsize Robert Sta\'nczy\\[-2pt]
\small Institute of Mathematics\\[-2pt]
\small University of Wroc{\l}aw, Poland
\and \normalsize Dorota Bors\\[-2pt]
\small Faculty of Mathematics and Computer Science\\[-2pt]
\small University of Lodz, Poland}
\date{}
\begin{document}
\maketitle
\vspace{-1.7em}
\begin{abstract}
We extend the global existence result announced by Bors and Sta\'nczy
for the classical Michie--King evolution (Commun. Math. Phys. 382 (2021),
1243--1262, Theorem 7.1). On a smooth bounded planar domain we impose
a Dirichlet gravitational potential and zero normal particle flux.
For bounded nonnegative initial data of mass $M<8\pi\theta$, where
$\theta$ is the temperature, we give a complete existence proof for
$N=1$ and extend the result to the coefficient $N=P'(n/\theta)$
proposed in the same paper. In each case we obtain a uniform bound
in time and prove uniqueness among bounded weak solutions whose
density gradients are square-integrable on every finite time interval.
The two equations share a free energy, but their diffusivities vanish
at different rates at vacuum. A second entropy controls the unweighted
density gradient. We derive an exact dissipation identity and prove
strong convergence of a parabolic relaxation as the two regularization
parameters vanish independently. Every trajectory is relatively compact
in $L^2$, and each limit point at large times has zero flux.
\end{abstract}

\section{Introduction and main results}\label{sec:intro}

In \emph{Models of Particles of the Michie--King Type}
\cite[Theorem~7.1]{CMP}, Bors and Sta\'nczy announced global existence
below the mass $8\pi\theta$ and sketched the main estimates. The present
paper extends that result to a second transport coefficient and proves
uniqueness, strong convergence of the regularization, and compactness
of trajectories for both equations.

A velocity cutoff changes the pressure of a self-gravitating gas most
strongly where the density is small. In the planar classical Michie--King
model the pressure is asymptotically linear at high density, but is
proportional to the three-halves power of the density near vacuum.
The first property determines the mass scale in the free energy.
The second prevents a direct use of the gradient estimate for linear
diffusion.

Let $\Om\subset\R^2$ be a bounded connected domain with $C^3$ boundary.
Fix the temperature $\theta>0$ and the kinetic normalization $a>0$.
For $z\ge0$ define $u=u(z)\ge0$ and $P$ by
\begin{equation}\label{eq:pressure}
 z=\frac a2(e^u-1-u),\qquad
 P(z)=\frac a2\left(e^u-1-u-\frac{u^2}{2}\right).
\end{equation}
The physical pressure is $p(s)=\theta^2P(s/\theta)$.
We write $r(s)=P'(s/\theta)$ and consider the two choices
\begin{equation}\label{eq:N}
 N(s)=1\quad\text{or}\quad N(s)=r(s),\qquad
 D(s)=\theta r(s)N(s),\qquad m(s)=sN(s).
\end{equation}
Here $D$ is the diffusivity and $m$ is the mobility. We use the positive
Dirichlet inverse $\G=(-\Delta_D)^{-1}$ and set $v=\G n$.
With $\nu$ denoting the outward normal, the system reads
\begin{equation}\label{eq:main}
 \begin{cases}
 n_t=\diver J,\quad J=D(n)\grad n-m(n)\grad v
      =N(n)\big(\grad p(n)-n\grad v\big)&\text{in }\Om\times(0,\infty),\\
 -\Delta v=n&\text{in }\Om\times(0,\infty),\\
 J\cdot\nu=0,\quad v=0&\text{on }\partial\Om\times(0,\infty),\\
 n(\cdot,0)=n_0&\text{in }\Om.
 \end{cases}
\end{equation}
The gravitational potential in \cite{CMP} is $\varphi=-v$.
The density boundary condition applies to the combined diffusion and
drift. For $N=r$, which vanishes at vacuum, we also recover the boundary
law for the flux inside the parentheses in a renormalized form
(Proposition~\ref{prop:renorm}).

Biler and Nadzieja \cite{BN} studied the corresponding problem with linear
pressure. For the same boundary conditions, the role of the Dirichlet
potential in the planar Keller--Segel problem is described in
\cite[Theorem A]{FLW}. General density--pressure laws were considered in
\cite{BS}, and a parabolic approximation of the potential in a
self-gravitating system was used in \cite{St}. For related aggregation
equations with degenerate diffusion and convolution potentials, see
\cite{BRB}. Here the Green operator depends on the domain. The sign of
the normal derivative of its potential enters both the density estimate
and the proof of uniqueness.

The announcement in \cite[Section~7]{CMP} concerns $N=1$. The discussion
on p.~1252 suggests $N=P'$ and raises the question of convergence to a
steady state. With $N=P'$ the diffusivity vanishes linearly at vacuum.
Even on a bounded density range the free-energy dissipation then
controls only a weighted density gradient. Our second entropy removes
this weight. For both equations we prove convergence to the equilibrium
set and give a sufficient condition for convergence to one equilibrium.
No symmetry or convexity of $\Om$ is assumed.

Write $\V=H^1(\Om)$, $\Ve=(H^1(\Om))'$ and $\qt=\Om\times(0,T)$.
Unmarked spatial integrals and norms are over $\Om$.
\begin{definition}\label{def:weak}
A bounded weak solution on $[0,T]$ is a nonnegative function
\[
 n\in L^\infty(\qt)\cap L^2(0,T;\V)\cap C([0,T];L^2(\Om)),
 \qquad n_t\in L^2(0,T;\Ve),
\]
with $n(0)=n_0$, $v=\G n$ and
\begin{equation}\label{eq:weak}
 \ip{n_t}{\zeta}+\int_\Om J\cdot\grad\zeta=0
 \qquad(\zeta\in\V)
\end{equation}
for almost every time. A global solution satisfies this definition on
each finite interval.
\end{definition}

The free energy and its dissipation are given by
\begin{align}
 F(s)&=\theta s\,u(s/\theta)-p(s),\qquad
 \E(f)=\int F(f)-\frac12\int f\G f, \label{eq:E}\\
 \xr(n,v)&=\frac{D(n)}{\sqrt{m(n)}}\grad n-\sqrt{m(n)}\grad v,
 \qquad \D(n,v)=\int|\xr(n,v)|^2. \label{eq:field}
\end{align}
We set $\xr=0$ on $\{n=0\}$. In fact $D/\sqrt m$ is bounded on
bounded positive intervals and $\grad n=0$ almost everywhere on the
zero set. Thus $J=\sqrt{m(n)}\,\xr$ almost everywhere.

\begin{theorem}[Global existence, boundedness and uniqueness]\label{thm:main}
Suppose $0\le n_0\in L^\infty(\Om)$ and
\begin{equation}\label{eq:mass}
 0<M=\int_\Om n_0<8\pi\theta.
\end{equation}
For each choice in \eqref{eq:N}, problem \eqref{eq:main} has a unique
global bounded weak solution. For every $t\ge0$ it satisfies
\[
 \int n(t)=M,\qquad \norm{n(t)}{\infty}\le K,\qquad
 \norm{v(t)}{W^{2,q}}\le C_q\quad(1<q<\infty).
\]
Here $K$ depends only on $\Om,a,\theta,M$ and $\norm{n_0}\infty$.
For all $0\le s\le t$,
\begin{equation}\label{eq:identity}
 \E(n(t))+\int_s^t\D(n,v)\dd \sigma=\E(n(s)).
\end{equation}
The solution is the strong limit of the two-parameter approximation
specified in Theorem~\ref{thm:strong}.
\end{theorem}

\begin{theorem}[Large-time limits]\label{thm:omega}
Under the assumptions of Theorem~\ref{thm:main}, the orbit
$\{n(t):t\ge0\}$ is relatively compact in $L^2(\Om)$. Its set $\omega$
of limits along sequences $t_j\to\infty$ is nonempty, compact and connected.
Each $f\in\omega$ belongs to $H^1(\Om)$, has mass $M$, satisfies
$0\le f\le K$ and obeys
\begin{equation}\label{eq:stat}
 \grad p(f)=f\grad\G f\quad\text{a.e. in }\Om,\qquad
 \E(f)=\lim_{t\to\infty}\E(n(t)).
\end{equation}
Moreover $\dist_{L^2}(n(t),\omega)\to0$. If the equilibria at this
mass and energy with the stated bound are isolated in $L^2$, then
$n(t)$ converges to one equilibrium.
\end{theorem}

Mass zero gives the zero solution. Our mass restriction is sharp for
coercivity of the free energy, as shown in Proposition~\ref{prop:critical}.
The evolution at equality is a separate question.

\paragraph{Strategy.}
The ratio $D/m$ is independent of $N$. It gives a common entropy that
controls the mass in the high-density region. We first estimate the
gradient only there. This suffices for a uniform bound on the density.
A second entropy with curvature $1/D$ then controls the full gradient,
even when $D(s)$ vanishes linearly at the origin. Both identities survive
the limit. The second recovers strong convergence of the density gradients.
Uniqueness uses a Neumann inverse for the density difference while keeping
the Dirichlet inverse in the drift.

\section{Pressure and the sharp energy bound}\label{sec:pressure}

\subsection{The planar law}
The two moments in \cite[(6), (30)--(31)]{CMP} reduce to
\[
 m_0(u)=\int_0^u(e^{u-y}-1)\dd y=e^u-1-u,\qquad
 m_1(u)=\int_0^u(e^{u-y}-1)y\dd y=m_0(u)-\tfrac12u^2 .
\]
Thus $z=am_0(u)/2$ and $P=am_1(u)/2$ give \eqref{eq:pressure}.
Since $m_1'=m_0$, differentiation for $z>0$ yields
\begin{equation}\label{eq:struct}
 P(z)=z-\frac a4u^2,\qquad
 P'(z)=1-\frac{u}{e^u-1}=z u'(z).
\end{equation}
The derivative of $P'$ with respect to $u$ is
$[e^u(u-1)+1]/(e^u-1)^2>0$. Hence $P'$ increases from zero to one.
At zero, $m_0(u)\sim u^2/2$ and $m_1(u)\sim u^3/6$, whence
\begin{equation}\label{eq:vac}
 u(z)\sim 2\sqrt{z/a},\qquad
 P(z)\sim\frac{2}{3\sqrt a}z^{3/2},\qquad P'(z)\sim\sqrt{z/a}.
\end{equation}
For clarity, with $a=2A\sigma_2$ in the notation of \cite{CMP},
the coefficient in \eqref{eq:vac} corrects the planar specialization
of \cite[(33)]{CMP}, which gives $1/(3\sqrt a)$. The exponent is unchanged.

Differentiating \eqref{eq:struct} via the parameter $u$ gives
$r'(s)\sim (2\sqrt{a\theta s})^{-1}$ at zero. Consequently, on
$0<s\le L$ for each finite $L$,
\begin{equation}\label{eq:compar}
 c_L\sqrt s\le r(s)\le C_L\sqrt s,\qquad
 c_L/\sqrt s\le r'(s)\le C_L/\sqrt s .
\end{equation}
In particular $D(s)\sim\sqrt{\theta s/a}$ for $N=1$ and
$D(s)\sim s/a$ for $N=r$. For either choice,
\begin{equation}\label{eq:F}
 F(0)=F'(0)=0,\qquad F'(s)=\theta u(s/\theta),\qquad
 F''(s)=\frac{\theta r(s)}s=\frac{D(s)}{m(s)}\quad(s>0).
\end{equation}
On $[0,L]$ this gives uniform convexity, since
$\inf_{0<s\le L}F''(s)>0$.

At high density $u(s/\theta)=\log s+\log(2/(a\theta))+o(1)$,
by \eqref{eq:pressure}. In fact $e^u\ge 2s/(a\theta)$ and
$p(s)\le\theta s$, so
\begin{align}
 F(s)&\ge\theta s\log s+\theta\big(\log(2/(a\theta))-1\big)s
       &&(s\ge0), \label{eq:flower}\\
 F(s)&=\theta s\log s+O(1+s) &&(s\ge0). \label{eq:fgrowth}
\end{align}
We take $0\log0=0$ and $\log_+s=\max\{0,\log s\}$ for $s>0$.
The linear error in \eqref{eq:flower} preserves the full leading coefficient.

\subsection{Dirichlet interaction}
\begin{proposition}\label{prop:critical}
For $f\in L^2(\Om)$, $f\ge0$ and $\int f=M>0$, one has
\begin{equation}\label{eq:int}
 I(f):=\int f\G f=\norm{\grad\G f}2^2
 \le \frac M{4\pi}\int f\log f+C_{\Om,M}.
\end{equation}
On this mass class,
\begin{equation}\label{eq:coercive}
 \E(f)\ge \left(\theta-\frac{M}{8\pi}\right)\int f\log_+ f-C.
\end{equation}
At $M=8\pi\theta$ the energy is bounded below but its sublevel sets
need not have bounded entropy. At $M>8\pi\theta$ it is unbounded below.
\end{proposition}
\begin{proof}
The sharp Moser--Trudinger inequality \cite{Moser} gives
\[
 \log\int e^q\le C_\Om+\frac{1}{16\pi}\norm{\grad q}2^2
 \qquad(q\in H^1_0(\Om)).
\]
Indeed, for $q\ne0$, bound $q$ by
$4\pi q^2/\norm{\grad q}2^2+\norm{\grad q}2^2/(16\pi)$.
Jensen's inequality for the probability density $f/M$ gives
\[
 \int fq\le \int f\log f-M\log M+M\log\int e^q.
\]
Taking $q=8\pi\G f/M$ and moving the gradient term to the left gives
\eqref{eq:int}. Now combine \eqref{eq:flower} and \eqref{eq:int},
using $s\log s\ge-1/e$ on $[0,1]$.

To check the endpoint, fix $x_0\in\Om$ and a nonnegative
$\rho\in C_c^\infty(B_1(0))$ of integral $M$. Set
$f_h(x)=h^{-2}\rho((x-x_0)/h)$ for small $h>0$.
Then $\int f_h\log f_h=2M\log(1/h)+O(1)$.
Near $(x_0,x_0)$ the Dirichlet Green kernel differs from
$-(2\pi)^{-1}\log|x-y|$ by a bounded function, by harmonic extension
of the boundary data. Scaling the logarithm and using \eqref{eq:fgrowth}
gives
\[
 \E(f_h)=2M\left(\theta-\frac{M}{8\pi}\right)\log(1/h)+O(1).
\]
This proves both assertions.
\end{proof}

\section{Parabolic relaxation and the first entropy}\label{sec:reg}

For $0<\eps,\tau\le1$ let $r_\eps=r+\eps$ and choose $N_\eps=1$
when $N=1$, $N_\eps=r_\eps$ when $N=r$. Put
\begin{equation}\label{eq:approxcoeff}
 D_\eps=\theta r_\eps N_\eps,\qquad
 m_\eps(s)=sN_\eps(s),\qquad F_\eps(s)=F(s)+\theta\eps(s\log s-s+1).
\end{equation}
Thus $D_\eps\ge\theta\eps^2$ and
$F_\eps''=D_\eps/m_\eps$ on $(0,\infty)$. Our approximation is
\begin{equation}\label{eq:approx}
 \begin{cases}
 n_t=\diver J_\eps,\quad J_\eps=D_\eps(n)\grad n-m_\eps(n)\grad v,\\
 \tau v_t=\Delta v+n,\\
 J_\eps\cdot\nu=0,\quad v=0\quad\text{on }\partial\Om,\\
 n(0)=n_0,\quad v(0)=\G n_0.
 \end{cases}
\end{equation}
The initial density can be used without smoothing. Until the end of
Section~\ref{sec:bounds} we replace $m_\eps(s)$ by the bounded function
\[
 b(s)=\min\{m_\eps(s_+),R\},\qquad
 R>2\max\{1,\norm{n_0}\infty\},
\]
and extend $D_\eps$ to negative arguments by $D_\eps(0)$.
We denote the resulting flux by $J_R$. The cutoff will be removed
by a bound independent of $R$.

\begin{lemma}[Construction with bounded mobility]\label{lem:cap}
For fixed $\eps,\tau,R$ the modified system has a nonnegative global
weak solution with $\int n(t)=M$ and, for every $T<\infty$,
\begin{align*}
 &n\in L^2(0,T;\V)\cap C([0,T];L^2),\qquad n_t\in L^2(0,T;\Ve),\\
 &v\in L^2(0,T;H^2\cap H^1_0)\cap C([0,T];H^1_0),\qquad
 v_t\in L^2(\qt).
\end{align*}
The density equation holds as in \eqref{eq:weak} with $J_R$,
and the potential equation holds almost everywhere.
\end{lemma}
\begin{proof}
Project the density equation in variational form onto the first $j$
Neumann eigenfunctions, including the constant, and the potential
equation onto the first $j$ Dirichlet eigenfunctions. Use the corresponding
$L^2$ projections of the initial data. The Neumann basis approximates
the entire test space $\V$. The variational equation imposes zero
normal flux for $J_R$ without imposing a separate Neumann condition
on the limiting density.

The finite-dimensional vector field is continuous, so Peano's theorem
gives local solutions. Suppressing projection indices, we test by $n$
and $-\Delta v$, respectively. With $d_\eps=\theta\eps^2$ we obtain
\begin{align*}
 \tfrac12(\norm n2^2)' +\tfrac{d_\eps}2\norm{\grad n}2^2
 &\le \tfrac{R^2}{2d_\eps}\norm{\grad v}2^2,\\
 \tfrac\tau2(\norm{\grad v}2^2)' +\tfrac12\norm{\Delta v}2^2
 &\le \tfrac12\norm n2^2 .
\end{align*}
Gronwall's inequality gives continuation to $T$ and uniform bounds
in $j$. Elliptic regularity controls $v$ in $L^2(0,T;H^2)$.
The projected potential equation controls $v_t$ in $L^2(\qt)$.
Since the Neumann projections are contractions in $H^1$ and the
coefficients are bounded, $n_t$ is bounded in $L^2(0,T;\Ve)$.

Compactness \cite{Simon} gives strong convergence along a subsequence
in $L^2(\qt)$ for $n$ and in $L^2(0,T;H^1)$ for $v$. The coefficients
converge almost everywhere and are bounded for fixed $R$. Multiplying
a fixed $L^2$ test field by these coefficients gives strong convergence
in $L^2$, which identifies the weak limits of the fluxes. Integrating
in time against tests that vanish at $T$ gives the initial data.
The Hilbert triple continuity theorem \cite{LM} gives the stated traces,
using the Dirichlet Laplacian for the trace of $v$.
A diagonal choice yields a global solution.

In the limit equation, testing with $\min(n,0)$ gives $n\ge0$ since
$b=0$ on the negative half-line. The constant test gives the mass,
and the same negative-part test for $v$ gives $v\ge0$.
\end{proof}

\subsection{Energy identity with a possibly vanishing mobility}
We record the argument also for the limit system. Denote the diffusivity
and mobility for the moment by $d$ and $\mu$, either $(D_\eps,b)$ or
$(D,m)$. Let $\Phi''=d/\mu$ on $(0,\infty)$ and normalize the value
and first derivative at $1$ to those of $F$. For the capped system we
write $\Phi=F_{\eps,R}$. It agrees with $F_\eps$ on $[0,R/2]$,
dominates $F_\eps$ everywhere by convexity of the difference, and has
at most quadratic growth for fixed parameters. For the limit $\Phi=F$.

Define
\begin{equation}\label{eq:complete}
 \begin{aligned}
 \mathcal H_\Phi(n,v)
 &=\int\Phi(n)-\int nv+\tfrac12\norm{\grad v}2^2\\
 &=\int\Phi(n)-\tfrac12 I(n)
      +\tfrac12\norm{\grad(v-\G n)}2^2 .
 \end{aligned}
\end{equation}
\begin{lemma}\label{lem:identity}
For the solution of Lemma~\ref{lem:cap}, or for any bounded weak
solution of \eqref{eq:main} with $\tau=0$, let
$J=d(n)\grad n-\mu(n)\grad v$. For $0\le s\le t$ one has
\begin{equation}\label{eq:capenergy}
 \mathcal H_\Phi(n(t),v(t))
 +\int_s^t\!\!\int_{\{n>0\}}\frac{|J|^2}{\mu(n)}
 +\tau\int_s^t\norm{v_t}2^2\dd\sigma
 =\mathcal H_\Phi(n(s),v(s)).
\end{equation}
For $\tau=0$ the last integral is omitted.
\end{lemma}
\begin{proof}
Let $\Phi_h''=d/(\mu+h)$ for $h>0$, with the same normalization.
The derivative $\Phi_h'$ is Lipschitz on the range in question.
Test with $\Phi_h'(n)-v$. For the time derivative we use
$\frac{d}{dt}\int\Phi_h(n)=\ip{n_t}{\Phi_h'(n)}$.
This chain rule follows by time smoothing in $L^2(0,T;\V)$ with
derivatives converging in $L^2(0,T;\Ve)$, using bounded continuous
second derivative and the spatial chain rule. Lipschitz truncations
used below follow by smoothing the scalar truncation, since the
Sobolev gradient vanishes almost everywhere on each level set.

For $\tau>0$, the product rule and $\Delta v+n=\tau v_t$ give
\[
 \frac{d}{dt}\left(-\int nv+\tfrac12\norm{\grad v}2^2\right)
 =-\ip{n_t}{v}-\tau\norm{v_t}2^2 .
\]
These product rules follow by the same time smoothing, using
$v\in L^2(0,T;H^2\cap H^1_0)$ and $v_t\in L^2(\qt)$.
For $\tau=0$, symmetry of $\G$ gives
$\frac{d}{dt}I(n)/2=\ip{n_t}{\G n}$ by time smoothing.
Finally,
\[
 \grad(\Phi_h'(n)-v)=\frac{J}{\mu(n)+h}
                -\frac{h\grad v}{\mu(n)+h}.
\]
After integration the error tends to zero by domination by
$|J||\grad v|$, since $J=0$ almost everywhere on $\{n=0\}$.
Monotone convergence applies to the dissipation and to the entropy
after subtracting its fixed tangent at $1$. The endpoints are finite
by the growth of $\Phi$ and $L^2$ continuity. This proves
\eqref{eq:capenergy}, including intervals starting at zero.
\end{proof}

For the capped solution the initial energy equals
$\int F_\eps(n_0)-I(n_0)/2$. Equations \eqref{eq:int},
\eqref{eq:coercive}, \eqref{eq:complete} and \eqref{eq:capenergy} give
\begin{equation}\label{eq:entropy}
 \sup_{t\ge0}\left(\int n\log_+n+\norm{\grad v}2^2\right)
 +\int_0^\infty\!\!\int_{\{n>0\}}\frac{|J_R|^2}{b(n)}
 +\tau\int_0^\infty\norm{v_t}2^2\dd t\le C .
\end{equation}
Here and below $C$ is independent of $R,\eps,\tau$ and time unless
a dependence is indicated. In particular, the bound for $\grad v$
uses both the square in \eqref{eq:complete} and \eqref{eq:int}.

\section{Bounds independent of the regularization}\label{sec:bounds}

\subsection{An estimate above a fixed density level}
Testing the density equation by $n$ gives an interaction term
$\int\grad Q_R(n)\cdot\grad v$, where $Q_R(s)=\int_0^s b(z)\dd z$.
We have $0\le Q_R(s)\le s^2$ for $s\ge0$, and $Q_R$ is Lipschitz
for fixed $R$. For almost every time, $v\in H^2\cap H^1_0$ and $v\ge0$,
so $\partial_\nu v\le0$ on the boundary. Indeed, in normal coordinates
$v(x-h\nu(x))/h$ tends to $-\partial_\nu v(x)$ in $L^2(\partial\Om)$
by the trace theorem and integration in the normal direction.
Consequently
\begin{equation}\label{eq:L2start}
 \begin{aligned}
 \tfrac12(\norm n2^2)' +\int D_\eps(n)|\grad n|^2
 &=\int_{\partial\Om}Q_R(n)\partial_\nu v+\int Q_R(n)(n-\tau v_t)\\
 &\le \int n^3+\tau\norm{v_t}2\norm n4^2 .
 \end{aligned}
\end{equation}
The traces of $Q_R(n)$ and $\partial_\nu v$ lie in
$L^2(\partial\Om\times(0,T))$. The volume terms are integrable for
fixed parameters by the planar embedding
$L^\infty(0,T;L^2)\cap L^2(0,T;H^1)\hookrightarrow L^4(\qt)$.

For $k>1$ put $w=(n-k)_+$, $X=\norm{\grad w}2^2$ and $Y=\norm n2^2$.
The key bounds are
\begin{equation}\label{eq:tail}
 \norm w1\le \int_{\{n>k\}}n\le\frac{C}{\log k},\qquad
 D_\eps(n)\ge \theta r(k)^2\quad\text{on }\{n>k\}.
\end{equation}
The first follows from \eqref{eq:entropy}. The planar
Gagliardo--Nirenberg inequalities on a bounded domain give
\begin{align}
 \int w^3&\le C\norm w1 X+C\norm w1^3,\label{eq:gn1}\\
 \norm w2^2&\le C\norm w1\sqrt X+C\norm w1^2,\label{eq:gn2}\\
 \norm w4^2&\le C\sqrt X\norm w2+C\norm w2^2.\label{eq:gn4}
\end{align}
Since $n\le k+w$ and $r(k)\to1$, we can choose $k$ so large that
$\int n^3\le\frac12\theta r(k)^2X+C_k$.
Fix this $k$ for the rest of the proof. Equations \eqref{eq:gn2}
and \eqref{eq:gn4}, with $\norm w1\le M$, imply
\[
 Y\le C(1+\sqrt X),\qquad
 \norm n4^2\le C(1+\sqrt X(1+\sqrt Y)).
\]
Young's inequality in \eqref{eq:L2start} now yields
\[
 Y'+cX\le C+\beta(t)(1+Y),\qquad
 \beta(t)=C\tau^2\norm{v_t(t)}2^2,\qquad
 \int_0^\infty\beta(t)\dd t\le C\tau .
\]
This is where the potential part of the dissipation is needed.
Since $Y\le C+X$, there is $\lambda>0$ with
$(1+Y)'+\lambda(1+Y)\le C+\beta(1+Y)$.
Multiplying by $\exp(\lambda t-\int_0^t\beta)$ proves
\begin{equation}\label{eq:L2}
 \sup_{t\ge0}\norm{n(t)}2\le C .
\end{equation}

\subsection{The drift and the density bound}
Let $S(t)=e^{t\Delta_D}$. The spectral theorem and elliptic regularity
give bounds from $L^2$ to $H^i$ of order
$C(1+t^{-i/2})e^{-ct}$ for $i=1,2$. Interpolation of $\grad S(t)f$
between $L^2$ and $H^1$ therefore gives
\[
 \norm{\grad S(t)f}4\le C(1+t^{-3/4})e^{-ct}\norm f2 .
\]
The right-hand kernel is integrable. In
\[
 v(t)=S(t/\tau)\G n_0+\int_0^{t/\tau}S(\sigma)n(t-\tau\sigma)\dd\sigma
\]
the first term is uniformly bounded in $H^2$ by commutation with
$\Delta_D$. Thus \eqref{eq:L2} gives
\begin{equation}\label{eq:drift}
 \sup_{t\ge0}\norm{\grad v(t)}4\le C.
\end{equation}

For $\ell=4,8,\ldots$ let $T_L(w)=\min(w,L)$ and set
\[
 H_L(w)=\ell\int_0^w T_L(z)^{\ell-1}\dd z,\qquad
 Z=T_L(w)^{\ell/2},\qquad Y_L=\int H_L(w).
\]
Testing with $\ell T_L(w)^{\ell-1}$ gives
\begin{equation}\label{eq:power}
 Y_L'+c\norm{\grad Z}2^2
 \le C\ell^2\int|\grad v|^2(Z^2+1).
\end{equation}
Indeed, on $0<w<L$ the diffusion controls
$4\theta r(k)^2(\ell-1)\norm{\grad Z}2^2/\ell$.
Absorb half of this term by Young's inequality and use
$b(n)^2 w^{\ell-2}\le4(w+k)^2w^{\ell-2}\le C_k(w^\ell+1)$.
The gradient of the test function vanishes elsewhere.

By \eqref{eq:drift} and \eqref{eq:gn4} applied to $Z$,
$\int|\grad v|^2 Z^2\le C\norm Z4^2
 \le C\norm{\grad Z}2\norm Z2+C\norm Z2^2$.
Thus \eqref{eq:power} implies
\[
 Y_L'+c_1\norm{\grad Z}2^2\le C\ell^4\norm Z2^2+C\ell^2.
\]
Add $\norm Z2^2$ on both sides and use \eqref{eq:gn2} in the form
$\norm Z2^2\le\eta\norm{\grad Z}2^2+C(1+\eta^{-1})\norm Z1^2$
with $\eta$ a sufficiently small multiple of $\ell^{-4}$. It follows that
\begin{equation}\label{eq:iteration}
 Y_L'+\int T_L(w)^\ell\le
 C\ell^8\left[1+\left(\int w^{\ell/2}\right)^2\right].
\end{equation}
All constants are independent of $\ell,L$. Observe that
$T_L(w)^\ell\le H_L(w)\le w^\ell$.

Suppose $\sup_t\int w^{\ell/2}$ is finite, as holds initially by
\eqref{eq:L2}, and denote the corresponding constant on the right of
\eqref{eq:iteration} by $B_\ell$. Integrating first on $[0,T]$ and
using monotone convergence gives $w\in L^\ell(\qt)$.
Next multiply \eqref{eq:iteration} by $e^t$ and integrate. The error
$\int_0^t e^\sigma\int[H_L(w)-T_L(w)^\ell]\dd\sigma$
vanishes as $L\to\infty$ by domination by $e^T w^\ell$. Hence
\[
 \int w(t)^\ell\le e^{-t}\int w(0)^\ell+(1-e^{-t})B_\ell.
\]
With $H=\max\{1,\norm{n_0}\infty\}$ and
$A_\ell=\max\{H^\ell,\sup_t\int w^\ell\}$ this gives
$A_\ell\le C\ell^8 A_{\ell/2}^2$.
The product of $(C\ell^8)^{1/\ell}$ over dyadic $\ell$ is finite, so
\begin{equation}\label{eq:Linfty}
 \sup_{t\ge0}\norm{n(t)}\infty\le K
\end{equation}
independently of $R,\eps,\tau$. The bound holds at every time by
$L^2$ continuity. Taking $R>2\max\{K,1,\norm{n_0}\infty\}$ removes
the cutoff. We have constructed global solutions of \eqref{eq:approx}
which satisfy \eqref{eq:capenergy} with $\Phi=F_\eps$ and $\mu=m_\eps$.

\section{A second entropy and passage to the limit}\label{sec:limit}

The first dissipation controls the square of a gradient with coefficient
$D^2/m$. For $N=r$ this coefficient is proportional to $\sqrt n$ near
vacuum. To obtain an unweighted estimate, define convex functions
$L_\eps,L$ by
\begin{equation}\label{eq:second}
 L_\eps''=1/D_\eps,\qquad L''=1/D,\qquad
 L_\eps(1)=L_\eps'(1)=L(1)=L'(1)=0.
\end{equation}
By \eqref{eq:compar}, on $0<s\le\max(1,K)$ we have
$1/D_\eps(s)\le 1/D(s)\le C_K/s$. The functions extend continuously
to zero, since $\int_0^1 s/D(s)\dd s<\infty$. Integrating twice shows
$L_\eps\uparrow L$ as $\eps\downarrow0$, uniformly on $[0,K]$ by
monotonicity and continuity. Also,
\begin{equation}\label{eq:ratio}
 h_\eps(s)=\frac{m_\eps(s)}{D_\eps(s)}
 =\frac{s}{\theta(r(s)+\eps)}\longrightarrow
 h(s)=\frac{s}{\theta r(s)},\qquad h(0)=0
\end{equation}
uniformly on $[0,K]$, since $s/r(s)^2$ is bounded there for $s>0$.

Testing \eqref{eq:approx} with $L_\eps'(n)$ gives, for $0\le s\le t$,
\begin{equation}\label{eq:Lidentity}
 \int L_\eps(n(t))+\int_s^t\!\!\int|\grad n|^2
 =\int L_\eps(n(s))+\int_s^t\!\!\int h_\eps(n)\grad v\cdot\grad n .
\end{equation}
Using \eqref{eq:entropy}, \eqref{eq:Linfty} and Young's inequality gives
\begin{equation}\label{eq:unit}
 \sup_{s\ge0}\int_s^{s+1}\norm{\grad n}2^2\dd t\le C,\qquad
 \int_0^\infty\norm{n_t}{\Ve}^2\dd t\le C.
\end{equation}
For the second bound use $\norm{n_t}{\Ve}\le\norm{J_\eps}2$,
$m_\eps(n)\le2K$ and \eqref{eq:entropy}.

\subsection{Compactness}
Let $\eps_j,\tau_j\to0$ independently. Denote the solutions just
constructed by $(n_j,v_j)$. By \eqref{eq:unit}, the compact embedding
$\V\Subset L^2(\Om)$ and \cite{Simon}, after extraction on every
finite interval we have
\begin{equation}\label{eq:compact}
 \begin{aligned}
 n_j&\to n &&\text{in }L^2(\qt),\ \text{a.e. in }\qt
          \text{ and in } C([0,T];\Ve),\\
 n_j&\rightharpoonup n &&\text{in }L^2(0,T;\V),\qquad
 (n_j)_t\rightharpoonup n_t\quad\text{in }L^2(0,T;\Ve).
 \end{aligned}
\end{equation}
Indeed, the bound on time derivatives gives equicontinuity in $\Ve$,
and $L^2\Subset\Ve$. In particular $n_j(t_j)\rightharpoonup n(t)$
in $L^2$ whenever $t_j\to t$. For the potentials,
\begin{equation}\label{eq:relax}
 -\Delta(v_j-\G n_j)=-\tau_j(v_j)_t,\qquad
 \norm{\tau_j(v_j)_t}{L^2(\qt)}^2\le C\tau_j.
\end{equation}
Elliptic regularity gives $v_j\to v=\G n$ in $L^2(0,T;H^2)$.
The functions $D_{\eps_j},m_{\eps_j}$ converge uniformly on $[0,K]$.
As in Lemma~\ref{lem:cap}, bounded convergence against fixed test
fields now gives
\[
 D_{\eps_j}(n_j)\grad n_j\rightharpoonup D(n)\grad n,\qquad
 m_{\eps_j}(n_j)\grad v_j\to m(n)\grad v
 \quad\text{in } L^2(\qt;\R^2).
\]
Passing to the limit gives \eqref{eq:weak}. The trace at zero follows
from \eqref{eq:compact}, and the Hilbert triple theorem gives
$n\in C([0,T];L^2)$. The solution is global by diagonal extraction,
has mass $M$ by testing with constants, and inherits \eqref{eq:Linfty}.
The bound on $v$ in Theorem~\ref{thm:main} follows by elliptic regularity.
Lemma~\ref{lem:identity} with $\tau=0$ proves \eqref{eq:identity}.

The limit solution also satisfies \eqref{eq:Lidentity} with $L,h$ in
place of $L_\eps,h_\eps$. Indeed, take a twice integrated primitive
with second derivative $1/(D+\delta)$, normalized at $1$ as in
\eqref{eq:second}, and test with its derivative. As $\delta\downarrow0$,
$D(n)/(D(n)+\delta)$ tends to one off vacuum and $\grad n=0$ on vacuum.
The drift coefficient is bounded by $h(n)$. Dominated convergence
proves the assertion and gives \eqref{eq:unit} also in the limit.

\subsection{The boundary condition for the second transport coefficient}
For $N=r$, write $g=\grad p(n)-n\grad v$. Equation \eqref{eq:weak}
expresses zero normal flux for $r(n)g$. The next identity recovers
the boundary condition for $g$ in \cite[(7)]{CMP} without division
by zero. This is a space--time formulation and does not assume a
classical normal trace for $g$ at each time.
\begin{proposition}\label{prop:renorm}
For $N=r$, put $U(s)=\int_0^s r(z)^{-1}\dd z$ and define
\[
 B=\theta r'(n)|\grad n|^2-\frac{nr'(n)}{r(n)}\grad v\cdot\grad n
 \quad\text{on }\{n>0\},\qquad B=0\quad\text{on }\{n=0\}.
\]
Then $B\in L^1(\qt)$ and for every smooth $\zeta$ on
$\overline\Om\times[0,T]$ with $\zeta(T)=0$,
\begin{equation}\label{eq:renorm}
 -\int_{\qt}U(n)\zeta_t-\int U(n_0)\zeta(0)
 +\int_{\qt}g\cdot\grad\zeta=\int_{\qt} B\zeta .
\end{equation}
Thus the identity $U(n)_t=\diver g+B$ has no boundary term for tests
with arbitrary boundary values.
\end{proposition}
\begin{proof}
Set $U_\delta(s)=\int_0^s r(z+\delta)^{-1}\dd z$ for $0<\delta\le1$.
Testing first with $U_\delta'(n)$ gives
\[
 \left[\int U_\delta(n)\right]_0^T
 =\int_{\qt}\frac{r'(n+\delta)}{r(n+\delta)^2}
       \big(\theta r(n)^2|\grad n|^2-nr(n)\grad v\cdot\grad n\big).
\]
By \eqref{eq:compar} on $(0,K+1]$, $U_\delta(s)\le C_K\sqrt{s}$ and
$sr(s)r'(s+\delta)/r(s+\delta)^2\le C_K$ on $[0,K]$.
Fatou's lemma on the first term therefore gives
$\int_{\qt\cap\{n>0\}} r'(n)|\grad n|^2<\infty$.
Now use $\zeta U_\delta'(n)$ as test. The flux $r(n)g/r(n+\delta)$
converges to $g$ and is dominated by $|g|$.
For $s>0$, $r(s)^2r'(s+\delta)/r(s+\delta)^2\le C_K r'(s)$
on the same range, by \eqref{eq:compar}. The gradient vanishes on
vacuum. Dominated convergence in the remaining terms proves
\eqref{eq:renorm}.
\end{proof}

\section{Uniqueness for both transport coefficients}\label{sec:unique}

We prove uniqueness on any finite interval on which the solutions
are bounded. The mass restriction is used for the global bounds only.
We adapt the negative Sobolev norm method for aggregation equations
\cite{BRB,AB} to the two boundary conditions in \eqref{eq:main}.

Let $n_1,n_2$ have the same initial data, let $v_i=\G n_i$, and take
$K$ to be a common bound on $[0,T]$. Put $w=n_1-n_2$ and let
$\psi$ solve
\[
 -\Delta\psi=w,\qquad \partial_\nu\psi=0,\qquad \int\psi=0 .
\]
This is possible since $\int w=0$. Define $y=\norm{\grad\psi}2^2$
and $A(s)=\int_0^s D(z)\dd z$. The mean-zero Neumann inverse is
symmetric from the mean-zero subspace of $\Ve$ to $\V$, so
$y$ is absolutely continuous and $y'/2=\ip{w_t}{\psi}$.
Testing the difference of the equations with $\psi$ yields
\begin{equation}\label{eq:neg}
 \begin{aligned}
 \tfrac12 y'+\int (A(n_1)-A(n_2))w
 &=\int(m(n_1)-m(n_2))\grad v_1\cdot\grad\psi\\
 &\quad+\int m(n_2)\grad\G w\cdot\grad\psi .
 \end{aligned}
\end{equation}
The second integral on the right is bounded by $Cy$, because
\[
 \norm{\grad\G w}2^2=\int w\G w=\int\grad\psi\cdot\grad\G w
 \le\sqrt y\,\norm{\grad\G w}2 .
\]
Elliptic $W^{2,4}$ estimates for the two boundary problems give
$\norm{\grad v_1}\infty+\norm{\grad\psi}\infty\le C_K$.

\subsection{The coefficient \texorpdfstring{$N=r$}{N = r}}
Here $m(s)=sr(s)$ and $D(s)=\theta r(s)^2$. By \eqref{eq:compar},
$|m'(s)|^2\le C_K D(s)$ for $0<s\le K$. Cauchy--Schwarz on the interval
between $\alpha,\beta\in[0,K]$ gives
\[
 |m(\alpha)-m(\beta)|^2
 \le C_K(\alpha-\beta)(A(\alpha)-A(\beta)).
\]
Young's inequality bounds the first integral on the right of
\eqref{eq:neg} by half of the diffusion term plus $Cy$. Thus
$y'\le Cy$ and $y(0)=0$ implies $y=0$.

\subsection{The coefficient \texorpdfstring{$N=1$}{N = 1}}
In this case $m(n_1)-m(n_2)=w$. Using $w=-\Delta\psi$ and integrating
by parts twice, we find
\begin{equation}\label{eq:hessian}
 \begin{aligned}
 \int w\,\grad v_1\cdot\grad\psi
 &=\int \grad^2 v_1[\grad\psi,\grad\psi]
   -\tfrac12\int \Delta v_1|\grad\psi|^2
   +\tfrac12\int_{\partial\Om}\partial_\nu v_1|\grad\psi|^2 .
 \end{aligned}
\end{equation}
The first integration uses $\partial_\nu\psi=0$. The boundary term in
the second is nonpositive because $v_1\ge0$ and $v_1=0$ on $\partial\Om$.
The $W^{2,4}$ bounds justify both integrations.

For even integers $q\ge2$ the planar estimate
$\norm f q\le C q\norm f{H^1}$ follows from the embedding
$W^{1,1}\hookrightarrow L^2$. Indeed, applying it to $|f|^j$ for $j\ge2$
and using Cauchy--Schwarz gives
\[
 \norm f{2j}^j\le Cj\norm f{2j-2}^{j-1}\norm f{H^1}.
\]
Iteration, first for smooth functions and then by density, proves the
estimate. Dirichlet $H^3$ regularity on the $C^3$ domain therefore gives
$\norm{\grad^2 v_1}q\le Cq\norm{n_1}{H^1}$ for almost every time.
By H\"older's inequality,
\[
 \left|\int\grad^2 v_1[\grad\psi,\grad\psi]\right|
 \le Cq\norm{n_1}{H^1}\norm{\grad\psi}{\infty}^{2/q}y^{1-1/q}.
\]
As $y$ is bounded, \eqref{eq:neg}--\eqref{eq:hessian} and
monotonicity of $A$ yield
\[
 y'\le C q\,a_1(t)y^{1-1/q},\qquad
 a_1(t)=1+\norm{n_1(t)}{H^1}\in L^1(0,T),
\]
with $C$ independent of $q$. On an interval starting at $s$ with
$y(s)=0$, integrate the inequality for $(y+\delta)^{1/q}$ and let
$\delta\downarrow0$. This gives
$y(t)^{1/q}\le C\int_s^t a_1(\sigma)\dd\sigma$.
Partition $[0,T]$ into finitely many intervals on each of which the
right-hand side is less than $1/2$. Letting $q\to\infty$ on successive
intervals proves $y=0$ everywhere. This completes the uniqueness proof.

\section{Strong convergence of the parabolic approximation}\label{sec:strong}

\begin{theorem}\label{thm:strong}
For the solutions of \eqref{eq:approx} constructed above, as
$\eps,\tau\to0$ with no relation between them, for every $T<\infty$,
\begin{align*}
 n_{\eps,\tau}&\to n
 &&\text{in } C([0,T];L^2)\cap L^2(0,T;H^1),\\
 v_{\eps,\tau}&\to \G n
 &&\text{in } C([0,T];H^1_0)\cap L^2(0,T;H^2).
\end{align*}
Moreover $J_\eps/\sqrt{m_\eps(n_{\eps,\tau})}\to\xr(n,\G n)$ in
$L^2(\qt;\R^2)$, with the quotient set to zero on vacuum, and
$\tau\int_0^T\norm{\partial_t v_{\eps,\tau}}2^2\dd t\to0$.
\end{theorem}

\begin{proof}
Use a subsequence as in \eqref{eq:compact} and write
$\xr_j=J_{\eps_j}/\sqrt{m_{\eps_j}(n_j)}$ with the stated convention.
By \eqref{eq:entropy}, after further extraction $\xr_j\rightharpoonup X$
in $L^2(\qt;\R^2)$. The convergence of the fluxes gives
$\sqrt{m(n)}X=J$. Hence $X=\xr(n,v)$ on $\{n>0\}$, and for $t_j\to t$
in $[0,T]$,
\begin{equation}\label{eq:lower}
 \liminf_j\int_0^{t_j}\!\!\int|\xr_j|^2
 \ge \int_0^t\!\!\int |X|^2\ge\int_0^t\D(n,v)\dd\sigma .
\end{equation}
For $t>0$ the first inequality follows by restricting to $[0,t-\delta]$
and then letting $\delta\downarrow0$. For $t=0$ it is immediate.

The initial energies tend to $\E(n_0)$ by \eqref{eq:approxcoeff}.
At $t_j$, $n_j(t_j)\rightharpoonup n(t)$ in $L^2$, so
$I(n_j(t_j))\to I(n(t))$ by compactness of $\G:L^2\to H^1_0$.
Use \eqref{eq:complete}, $F_{\eps_j}\ge F$, convexity of $F$, and
\eqref{eq:lower} in the approximate energy identity. The lower bounds
for the energy and dissipation already sum to $\E(n_0)$ by
\eqref{eq:identity}. Each lower bound is therefore attained in the
limit, and the nonnegative remainder terms vanish. In particular,
\begin{equation}\label{eq:trace}
 \int F(n_j(t_j))\to\int F(n(t)),\qquad
 \norm{\grad(v_j(t_j)-\G n_j(t_j))}2\to0 .
\end{equation}
Uniform convexity of $F$ on $[0,K]$ upgrades the weak convergence to
strong $L^2$ convergence. Indeed, subtract the tangent at $n(t)$ and
bound the remainder below by $c_K|n_j(t_j)-n(t)|^2$.
The convergence at arbitrary $t_j\to t$ implies both uniform-in-time
claims by compactness of $[0,T]$ and continuity of $n$ and $\G n$.

Taking $t_j=T$ in \eqref{eq:lower} gives equality throughout. Thus
$X=0$ also on vacuum, the norms of $\xr_j$ converge to the norm of
$\xr(n,v)$, and the potential dissipation tends to zero.
This proves strong convergence of the dissipation fields.

Finally, use \eqref{eq:Lidentity} on $[0,T]$.
Both endpoint integrals converge by uniform convergence of $L_{\eps_j}$
and the trace convergence in \eqref{eq:trace} and uniform convexity. By \eqref{eq:ratio} and
\eqref{eq:relax}, $h_{\eps_j}(n_j)\grad v_j\to h(n)\grad v$ in
$L^2(\qt;\R^2)$. Pairing with the weakly convergent $\grad n_j$ and
using the limit identity gives
$\norm{\grad n_j}{L^2(\qt)}\to\norm{\grad n}{L^2(\qt)}$.
This proves strong gradient convergence. Every sequence of parameters
tending to zero has such a subsequence, and uniqueness identifies all
limits. The assertions follow for the full family.
\end{proof}

\section{Approach to the stationary set}\label{sec:asympt}

\begin{proof}[Proof of Theorem~\ref{thm:omega}]
By \eqref{eq:identity} and \eqref{eq:coercive},
$\E(n(t))\downarrow E_\infty>-\infty$ and
$\int_0^\infty\D(n,v)\dd t<\infty$. Take any $t_j\to\infty$ and put
$d_j=\int_{t_j}^{t_j+1}\D(n,v)\dd t$. By \eqref{eq:unit} we may
choose times $s_j\in[t_j,t_j+1]$ such that
\[
 \norm{\grad n(s_j)}2^2\le 3C,\qquad \D(n(s_j),v(s_j))\le 3d_j .
\]
Indeed, each bound fails on a set of length at most $1/3$, and we may
avoid the exceptional times in the spatial identities.
A subsequence of $n(s_j)$ converges weakly in $H^1$ and strongly in
$L^2$ to some $f$ of mass $M$ with $0\le f\le K$.
Since $\norm{J(s_j)}2^2\le K\D(n(s_j),v(s_j))\to0$, passage to the
limit in the flux gives
$N(f)(\grad p(f)-f\grad\G f)=0$.
On $\{f>0\}$ divide by $N(f)$, and on $\{f=0\}$ use
$\grad f=0$ almost everywhere. Hence \eqref{eq:stat} holds, including
the energy assertion by strong $L^2$ convergence.

To return to the original times, \eqref{eq:weak} gives
\[
 \norm{n(t_j)-n(s_j)}{\Ve}
 \le\int_{t_j}^{t_j+1}\norm{J(t)}2\dd t\le\sqrt{K d_j}\longrightarrow0 .
\]
Thus $n(t_j)\rightharpoonup f$ in $L^2$. Compactness of $\G$ and
$\E(n(t_j))\to\E(f)$ give convergence of the integrals of $F$.
Uniform convexity again yields strong $L^2$ convergence.

Together with continuity on finite intervals, this proves relative
compactness of the orbit. Its limit set is the nested intersection of
the compact connected sets
$\overline{\{n(t):t\ge j\}}^{\,L^2}$, $j=1,2,\ldots$.
It is nonempty and connected. Relative compactness gives convergence
of the distance to this set, since any contrary sequence has a
subsequence converging to a point of the set. If all the indicated
equilibria are isolated, connectedness forces the limit set to be a
singleton.
\end{proof}

\begin{remark}[Equilibria with vacuum]
The two evolutions have the same zero-flux equilibria. For any such
$f$ as in \eqref{eq:stat}, the enthalpy $F'(f)$ satisfies
\[
 \grad F'(f)=\mathbf 1_{\{f>0\}}\grad\G f .
\]
To see this, differentiate $F'(f+\delta)$ and use \eqref{eq:stat} on
$\{f>0\}$. The factor multiplying $\grad\G f$ is
$f r(f+\delta)/((f+\delta)r(f))$, bounded uniformly for $0<\delta\le1$
by \eqref{eq:compar}. On vacuum the gradient is zero. Passing to the
limit gives the formula. Thus $F'(f)\in W^{1,\infty}$, and $f$ has a
continuous representative by inversion. On each connected component
of its positive set,
\[
 F'(f)=\G f+c_i,\qquad
 f=\frac{a\theta}{2}\left[
 \exp\left(\frac{\G f+c_i}{\theta}\right)-1-\frac{\G f+c_i}{\theta}\right].
\]
The argument determines a constant on each component. It does not
require a common constant across vacuum regions.
\end{remark}

\paragraph{Scope of the result.}
The strict mass condition is used to make the high-density tail
uniformly small in \eqref{eq:tail}. At the critical mass the concentrating
family in Proposition~\ref{prop:critical} has bounded energy, so the
same tail argument cannot follow from an energy bound alone. A second
question, already present below critical mass, is whether a trajectory
can have more than one limit point when the stationary profiles are
not isolated.

\paragraph{Acknowledgement.}
OpenAI's ChatGPT assisted with the development and checking of the
analytical arguments and with the preparation of the manuscript.

\clearpage
\paragraph{Lean formalization.}
The companion Lean~4 project \emph{Planar}~\cite{Planar} formalizes
the pressure law, selected entropy estimates and several steps in the
proofs of uniqueness and convergence. The construction of approximate
solutions and the compactness estimates remain hypotheses in the
formal proofs.


\begin{thebibliography}{10}
\raggedright\setlength{\itemsep}{0.65em}
\bibitem{AB}
J. Azzam and J. Bedrossian,
\emph{Bounded mean oscillation and the uniqueness of active scalar equations},
Trans. Amer. Math. Soc. \textbf{367} (2015), 3095--3118.
\doi{10.1090/S0002-9947-2014-06040-6}.

\bibitem{BRB}
J. Bedrossian, N. Rodr\'iguez and A. L. Bertozzi,
\emph{Local and global well-posedness for aggregation equations and
Patlak--Keller--Segel models with degenerate diffusion},
Nonlinearity \textbf{24} (2011), 1683--1714.
\doi{10.1088/0951-7715/24/6/001}.

\bibitem{BN}
P. Biler and T. Nadzieja,
\emph{Existence and nonexistence of solutions for a model of gravitational
interaction of particles, I}, Colloq. Math. \textbf{66} (1993), 319--334.
\doi{10.4064/cm-66-2-319-334}.

\bibitem{BS}
P. Biler and R. Sta\'nczy,
\emph{Parabolic-elliptic systems with general density-pressure relations},
\href{https://www.kurims.kyoto-u.ac.jp/~kyodo/kokyuroku/contents/pdf/1405-3.pdf}
{RIMS K\^oky\^uroku \textbf{1405} (2004), 31--53}.

\bibitem{CMP}
D. Bors and R. Sta\'nczy,
\emph{Models of particles of the Michie--King type},
Commun. Math. Phys. \textbf{382} (2021), 1243--1262.
\doi{10.1007/s00220-021-03981-8}.

\bibitem{FLW}
J. Fuhrmann, J. Lankeit and M. Winkler,
\emph{A double critical mass phenomenon in a no-flux-Dirichlet
Keller--Segel system}, J. Math. Pures Appl. \textbf{162} (2022), 124--151.
\doi{10.1016/j.matpur.2022.04.004}.

\bibitem{LM}
J.-L. Lions and E. Magenes,
\emph{Non-Homogeneous Boundary Value Problems and Applications}, vol.~1,
Grundlehren Math. Wiss. \textbf{181}, Springer, Berlin, 1972.
\doi{10.1007/978-3-642-65161-8}.

\bibitem{Moser}
J. Moser, \emph{A sharp form of an inequality by N. Trudinger},
\href{https://iumj.org/article/2133/}{Indiana Univ. Math. J.
\textbf{20} (1971), 1077--1092}.

\bibitem{Simon}
J. Simon, \emph{Compact sets in the space $L^p(0,T;B)$},
Ann. Mat. Pura Appl. (4) \textbf{146} (1987), 65--96.
\doi{10.1007/BF01762360}.

\bibitem{St}
R. Sta\'nczy, \emph{On an evolution system describing self-gravitating
particles in microcanonical setting}, Monatsh. Math. \textbf{162}
(2011), 197--224. \doi{10.1007/s00605-010-0218-8}.

\bibitem{Planar}
\emph{Planar}. Source repository for the Lean~4 formalization
accompanying this paper.
\url{https://github.com/stanczr-star/Planar}.
\end{thebibliography}
\end{document}